\documentclass[leqno,11pt,a4paper]{amsart}
\usepackage[margin=2.5cm]{geometry}

\usepackage[dvipsnames]{xcolor}
\usepackage[normalem]{ulem}
\usepackage{fullpage}
\usepackage{pdflscape}
\usepackage{longtable}
\usepackage{booktabs}
\usepackage{colortbl}
\usepackage{verbatim}
\usepackage{enumitem}
\usepackage{multirow}
\usepackage{makecell}
\usepackage{pdfsync}

\usepackage{amsthm}
\usepackage{hyperref}
\hypersetup{hidelinks}
\usepackage{enumitem}
\usepackage{url}
\usepackage{pdflscape}
\usepackage{longtable}
\usepackage{booktabs}
\usepackage{colortbl}
\newcommand{\evnrow}{\rowcolor[gray]{0.95}}
\newcommand{\oddrow}{}

\usepackage[margin=2.5cm]{geometry}

\usepackage{pdflscape}
\usepackage{longtable}
\usepackage{booktabs}
\usepackage{colortbl}
\usepackage{verbatim}
\usepackage{enumitem}

\usepackage{mathdots}

\usepackage[english]{babel}
\usepackage{lipsum}
\usepackage{amsthm}
\usepackage{todonotes}
\usepackage[vcentermath]{youngtab}

\theoremstyle{plain}
\newtheorem{lema}{Lemma}[section]
\newtheorem{prop}[lema]{Proposition}
\newtheorem{thrm}[lema]{Theorem}

\theoremstyle{remark}

\newtheorem{rmk}[lema]{Remark}

\theoremstyle{definition}
\newtheorem{dfn}[lema]{Definition}

\def\ZZ{{\mathbb Z}}

\def\CC{{\mathbb C}}

\def\PP{{\mathbb P}}
\def\Gr{\mathrm{Gr}}
\def\wp2{\mathrm{w}(\PP^2\times \PP^2)}

\def\w{{\mathrm{w}}}

\def\Proj{\mathrm{Proj}}

\def\Pic{\mathrm{Pic}}

\def\Sing{\mathrm{Sing}}

\newcommand{\recip}[1]{\frac{1}{#1}}
 
 \newcommand{\half}{\recip2}

 \newcommand{\Oh}{\mathcal O}

 \newcommand{\Cstar}{\CC^{\times}}

\usepackage{amstext}

\begin{document}


\author[M.I.~Qureshi]{Muhammad Imran Qureshi}
\address{{Department} of Mathematics, KFUPM, Dhahran, Saudi Arabia, 31261 
}
\address{Interdisciplinary Research Center for Intelligent Secure Systems,  KFUPM, Dhahran, Saudi Arabia, 31261} 
\email{imran.qureshi@kfupm.edu.sa}
\keywords{Fano manifolds, weighted Grassmannians,
Gorenstein formats, Pfaffian varieties, Hilbert series}

\subjclass[2020]{Primary 14J45;
Secondary 14M15, 14M07, 14Q15}
\title{Classification of Fano manifolds in weighted Grassmannians}

\begin{abstract}
We classify smooth Fano manifolds of dimensions four,
five and six arising as well-formed quasilinear complete
intersections in weighted projective cones over $\w\Gr(2,5)$. For $2\leq k\leq m-2$, we prove that
quasismooth quasilinear complete intersections in
weighted projective cones over $\w\Gr(k,m)$ have
dimension at most $k(m-k)$. For smooth projective
varieties in $\w\Gr(2,5)$ format, we establish an
upper bound on the adjunction parameter, reducing the classification to a finite computational search.
We obtain precisely $32$ families, comprising $19$
families of sixfolds, eight families of fivefolds
and five families of fourfolds. Every fourfold and
fivefold family arises by successive weight-one
linear sections of a sixfold family, forming Fano
ladders of constant coindex.
\end{abstract}

\maketitle

\section{Introduction}

A smooth projective variety $X$ is called a \emph{Fano manifold} if its
anticanonical divisor $-K_X$ is ample. Its \emph{Fano index} $\iota_X$ is the largest
integer $r\geq1$ such that $-K_X\sim rA$ for
some Cartier divisor $A$. Its \emph{Fano coindex} is
$c_X=\dim X+1-\iota_X$.  Fano manifolds play a fundamental
role in higher-dimensional algebraic geometry, in particular in the
birational classification of algebraic varieties and the minimal model
programme. The boundedness theorem of Koll\'ar--Miyaoka--Mori shows that
there are only finitely many deformation families of smooth Fano manifolds
in each fixed dimension \cite{KMM}. Their classification is complete in
dimensions at most three \cite{Isk1,Isk2,Isk-Pro,MM,MM2}, whereas a general
classification in higher dimensions remains open.

One approach to the classification of Fano manifolds is to study their (sub-)anticanonical models as subvarieties of weighted projective spaces. In particular, smooth Fano weighted complete intersections have been investigated in \cite{Ovch-1,PS-bounds}. Building on these earlier results, \cite{QFWCI} established a complete classification of 1180 families of smooth Fano weighted complete intersections in dimensions $6\leq n\leq10$ that are not intersections with linear cones.

To extend these constructions beyond complete intersections, one
can use Gorenstein formats \cite{BKZ}. These include Pfaffian and
determinantal formats arising from weighted homogeneous varieties
such as Grassmannians and flag varieties \cite{wg,QS,QS2,BKQ,QMOC}.
Their graded resolutions determine the Hilbert series
and canonical class, while the defining equations are used to  establish
quasismoothness and determine the singularities. Together with computational
methods developed in \cite{QJSC,BKZ}, these techniques have also
been used to construct smooth Fano fourfolds in \cite{QBAM}.
One of the most commonly used formats beyond complete
intersections is the codimension-three Pfaffian format
associated with the Pl\"ucker embedding of
$\Gr(2,5)$ in $\PP^9$. Its weighted analogue is
described in Section~\ref{sec:wg}.

We study smooth Fano manifolds
of dimensions four, five and six arising as quasilinear
complete intersections in weighted projective cones over
$\w\Gr(2,5)$. We restrict attention to well-formed
embeddings. {Throughout, for a smooth projective variety $X$ with a
well-formed codimension-three Pfaffian presentation in
$\w\Gr(2,5)$ format, we write $D$ for the ample Cartier
divisor class determined by $\Oh_X(D)\cong\Oh_X(1)$.
The existence of this class follows from
Lemma~\ref{lema:ambient-weight-bounds}.}

\begin{thrm}\label{thrm:main}
There are precisely $32$ families of smooth Fano
manifolds $X^n$, with $4\leq n\leq6$, arising
as quasilinear complete intersections in weighted
projective cones over $\w\Gr(2,5)$, with well-formed
codimension-three Pfaffian presentations.

The families are distributed by dimension and
Fano coindex $c_X=n+1-\iota_X$, where
$-K_X\sim\iota_XD$, as follows:
\begin{center}
\normalfont
\renewcommand*{\arraystretch}{1.5}
\begin{tabular}{|c|c|c|c|c|c|c|}
\hline
\multirow{2}{*}{Dimension}
& \multicolumn{5}{c|}{Coindex $c_X$}
& \multirow{2}{*}{Total}\\
\cline{2-6}
& $2$ & $3$ & $4$ & $5$ & $6$ &\\
\hline\hline
\evnrow 6 & 1 & 0 & 4 & 3 & 11 & 19\\
\hline
\oddrow 5 & 1 & 0 & 4 & 3 & 0 & 8\\
\hline
\evnrow 4 & 1 & 0 & 4 & 0 & 0 & 5\\
\hline\hline
\oddrow Total & 3 & 0 & 12 & 6 & 11 & 32\\
\hline
\end{tabular}
\end{center}
Every family in dimension four or five is obtained by successive weight-one linear sections of a six-dimensional family, forming Fano ladders of constant coindex.
\end{thrm}
The classification relies on two bounds established in
Propositions~\ref{prop:dimension-bound-general-cone}
and~\ref{prop:pfaffian-q-bound}.
First, we prove that quasismooth quasilinear complete
intersections in weighted projective cones over
$\w\Gr(k,m)$, where $2\leq k\leq m-2$, have dimension
at most $k(m-k)$. Second, for smooth projective varieties
$X^n\subset\PP(a_0,\ldots,a_{n+3})$ with well-formed
codimen\-sion-three Pfaffian presentations in
$\w\Gr(2,5)$ format, we establish an upper
bound on the adjunction parameter $q$ in terms
of the dimension and the canonical weight.
Writing $K_X\sim\alpha_X D$, we prove that
\[
  q\leq6n+11+6\max\{\alpha_X,-1\}.
\]
Specialising these results to smooth Fano manifolds
in $\w\Gr(2,5)$ format gives
\[
 n\leq6,\qquad q\leq6n+5\leq41.
\]
Thus, our exhaustive computational search for
$1\leq q\leq41$ covers all possibilities under
the hypotheses of Theorem~\ref{thrm:main}.
We subsequently establish that each numerical
candidate admits a smooth realisation.

\section{Weighted Grassmannians and classification bounds}
\label{sec:wg}

We recall the construction of weighted Grassmannians
and describe quasilinear complete intersections in
their weighted projective cones. We then establish
the dimension and adjunction parameter bounds required
for the proof of Theorem~\ref{thrm:main}.
\subsection{Weighted Grassmannians and quasilinear sections}

\begin{dfn}[Weighted Grassmannian \cite{wg}]
Let
\[
\Gr(k,m)\subset\PP^{\binom{m}{k}-1}
\]
be the Grassmannian of $k$-dimensional subspaces of
$\CC^m$ in its Pl\"ucker embedding, with homogeneous
coordinates $x_I$ indexed by the $k$-element subsets
$I\subset\{1,\ldots,m\}$.

Choose a vector $\mathbf{w}=(w_1,\ldots,w_m)$ of rational
numbers such that
\[
 d_I=\sum_{i\in I}w_i\in\ZZ_{>0}
 \qquad\text{for all } |I|=k.
\]
The action of $\Cstar$ on the affine cone
$\widehat{\Gr}(k,m)$, given by
\[
 \lambda\cdot x_I=\lambda^{d_I}x_I,
\]
defines the \emph{weighted Grassmannian}
\[
 \w\Gr(k,m)=
 \bigl(\widehat{\Gr}(k,m)\setminus\{0\}\bigr)/\Cstar.
\]
It has a natural weighted Pl\"ucker embedding
$\w\Gr(k,m)\subset\PP(d_I:|I|=k)$.
\end{dfn}

\begin{dfn}[Quasilinear complete intersection]
\label{dfn:quasilinear-ci}
Let
\[
 R_{\mathrm{Pl}}=\CC[x_I:|I|=k]/I_{\mathrm{Pl}}
\]
be the homogeneous coordinate ring of $\w\Gr(k,m)$,
where $\deg x_I=d_I$ and $I_{\mathrm{Pl}}$ is the
Pl\"ucker ideal. Adjoining variables $y_1,\ldots,y_s$
of weights $b_1,\ldots,b_s$, we obtain the weighted
projective cone
\[
 Y=\Proj\left(R_{\mathrm{Pl}}[y_1,\ldots,y_s]\right)
 \subset\PP\bigl((d_I)_{|I|=k},b_1,\ldots,b_s\bigr).
\]
A subvariety
\[
 X=Y\cap V(F_1,\ldots,F_\ell)
\]
is called a \emph{quasilinear complete intersection}
if the weighted homogeneous forms $F_1,\ldots,F_\ell$
form a regular sequence in
$R_{\mathrm{Pl}}[y_1,\ldots,y_s]$ and their linear
terms allow us to eliminate distinct Pl\"ucker
coordinates $x_{I_1},\ldots,x_{I_\ell}$, with
$\deg F_\alpha=d_{I_\alpha}$.
After elimination, we obtain an embedding
\[
 X\hookrightarrow
 \PP\bigl((d_I)_{|I|=k,\,I\notin
 \{I_1,\ldots,I_\ell\}},b_1,\ldots,b_s\bigr)
\]
of the same codimension as the original Pl\"ucker
embedding.
\end{dfn}

\begin{dfn}[Well-formedness and quasismoothness]
\label{dfn:well-formed-quasismooth}
Let $X\subset\PP=\PP(a_0,\ldots,a_N)$ be a quasilinear
complete intersection in the ambient space obtained
after elimination in Definition~\ref{dfn:quasilinear-ci}.
The ambient space $\PP$ is \emph{well formed} if
\[
 \gcd(a_0,\ldots,\widehat{a_i},\ldots,a_N)=1
 \qquad\text{for every } i=0,\ldots,N,
\]
where the hat denotes omission. We say that $X$ is
\emph{well formed} if $\PP$ is well formed and
$X\cap\Sing\PP$ has codimension at least two in $X$. We say that $X$ is \emph{quasismooth} if its affine
cone $\widehat X\subset\CC^{N+1}$ is smooth away
from the origin.
\end{dfn}

The defining ideal of $\w\Gr(k,m)$ is generated by
the quadratic Pl\"ucker relations. For $k=2$, write
$x_{ij}=x_{\{i,j\}}$ and $d_{ij}=w_i+w_j$ for $i<j$.
The Pl\"ucker relations are the $4\times4$ Pfaffians
of the $m\times m$ skew-symmetric matrix $P=(x_{ij})$,
and $\w\Gr(2,m)$ has dimension $2m-4$ and codimension
$\binom{m-2}{2}$.

In particular, $\w\Gr(2,5)$ has dimension six and
codimension three, and is defined by the five maximal
Pfaffians of $P$, whose entries above the main
diagonal are given by
\[
\begin{pmatrix}
x_{12}&x_{13}&x_{14}&x_{15}\\
&x_{23}&x_{24}&x_{25}\\
&&x_{34}&x_{35}\\
&&&x_{45}
\end{pmatrix},
\qquad x_{ji}=-x_{ij}\ (i<j),\qquad x_{ii}=0.
\]
Let $G=\w\Gr(2,5)$ and $W=\sum_{i=1}^5 w_i$.
The Pfaffian obtained by omitting row and column
$i$ has degree $p_i=W-w_i$, and the adjunction
parameter of the format is $q=2W$.
The Pfaffian resolution gives the Hilbert series
\begin{equation}\label{eq:wgr25-hilbert}
 H_G(t)=\frac{N(t)}{\prod_{i<j}(1-t^{d_{ij}})},
 \qquad
 N(t)=1-\sum_{i=1}^5 t^{p_i}
 +\sum_{i=1}^5 t^{q-p_i}-t^q.
\end{equation}
Since $\sum_{i<j}d_{ij}=4W=2q$, adjunction gives
$\omega_G\cong\Oh_G(-q)$ whenever $G$ is well formed.

Let $X^n$ be a quasilinear complete intersection
in a weighted projective cone over $G$.
After eliminating the corresponding Pl\"ucker
coordinates, write $x_0,\ldots,x_{n+3}$ for the
remaining coordinates, with $\deg x_\nu=a_\nu$.
Substitution in $P$ gives a $5\times5$
skew-symmetric matrix $M=(m_{ij})$, where
\[
 m_{ij}\in\CC[x_0,\ldots,x_{n+3}]_{d_{ij}},
 \qquad 1\leq i<j\leq5.
\]
Its five maximal Pfaffians define
$X\subset\PP(a_0,\ldots,a_{n+3})$.

Conversely, if the maximal Pfaffians of such a
matrix define a subvariety of codimension three,
we recover it as a quasilinear complete intersection
in a weighted projective cone over $G$ by adjoining
$x_0,\ldots,x_{n+3}$ as cone variables and imposing
the ten equations
\[
 x_{ij}-m_{ij}(x_0,\ldots,x_{n+3})=0,
 \qquad 1\leq i<j\leq5.
\]
Since each defining hypersurface eliminates a
coordinate of weight equal to its degree, the
Hilbert numerator remains unchanged. Thus
\[
 H_X(t)=\frac{N(t)}
 {\prod_{\nu=0}^{n+3}(1-t^{a_\nu})},
\]
where $N(t)$ is given by \eqref{eq:wgr25-hilbert}.
The integer
\[
 \alpha_X=q-\sum_{\nu=0}^{n+3}a_\nu
\]
is called the \emph{canonical weight} of $X$.
For a smooth well-formed $X$, adjunction gives
\[
 K_X\sim\alpha_XD.
\]
In particular, $X$ is Fano if and only if
$\alpha_X<0$.

\subsection{The dimension bound}

We now establish a dimension bound for quasismooth
quasilinear complete intersections in weighted projective
cones over $\w\Gr(k,m)$. The key observation is that
quasismoothness forces such a variety to avoid the
vertex of the cone, which restricts the number of
defining equations relative to the number of
adjoined variables.

\begin{prop}\label{prop:dimension-bound-general-cone}
Let $2\leq k\leq m-2$ and let $Y$ be a weighted
projective cone over $\w\Gr(k,m)$, obtained by
adjoining $s$ weighted variables.
Let $X^n\subset Y$ be a quasismooth quasilinear
complete intersection of $\ell$ hypersurfaces
in $Y$. Then $n\leq k(m-k)$.
\end{prop}

\begin{proof}
The weighted Grassmannian $\w\Gr(k,m)$ has
dimension $k(m-k)$. Hence $\dim Y=k(m-k)+s$,
and $n=k(m-k)+s-\ell$. If $s=0$, the result
is immediate, so assume $s\geq1$.  Let $V=\PP(b_1,\ldots,b_s)$ be the vertex of
the weighted cone, where $b_1,\ldots,b_s$
are the weights of the cone variables.
Then $\dim V=s-1$.

The variety $X$ cannot meet $V$.
Indeed, the Pl\"ucker equations defining
$\w\Gr(k,m)$ are quadratic in the Pl\"ucker
coordinates. Thus all their first derivatives
vanish along the affine cone over $V$.
The codimension of the Pl\"ucker embedding is
$c=\binom{m}{k}-1-k(m-k)>0$. At any nonzero point of the affine cone over
$X\cap V$, the $\ell$ additional equations
contribute at most $\ell$ independent differentials,
whereas the expected codimension of $X$ in the
ambient weighted projective space is $c+\ell$.
Therefore the affine cone over $X$ would be singular
at a nonzero point, contradicting quasismoothness.

Suppose now that $\ell<s$. Since $V$ has
dimension $s-1$, its intersection with $\ell$
hypersurfaces of positive degrees cannot be empty.
Hence $X\cap V\neq\emptyset$, a contradiction.
Consequently, $\ell\geq s$, and therefore
$n=k(m-k)+s-\ell\leq k(m-k)$.
\end{proof}

\begin{rmk}
The bound is sharp: the ordinary Grassmannian
$\Gr(k,m)$, with its Pl\"ucker embedding, attains
the bound. In particular, $\Gr(2,5)\subset\PP^9$
is a six-dimensional smooth Fano manifold in
the format under consideration.
\end{rmk}

\subsection{The adjunction parameter bound}

We first establish two results concerning the ambient
weights of smooth projective varieties in
$\w\Gr(2,5)$ format. The first restricts the individual
weights, while the second bounds their product using
the Hilbert series. Combining these results with
adjunction gives an upper bound on the adjunction
parameter in terms of the dimension and canonical
weight.

\begin{lema}\label{lema:ambient-weight-bounds}
Let $X^n\subset\PP(a_0,\ldots,a_{n+3})$ be a smooth
projective variety of dimension $n\geq1$ with a
well-formed codimension-three presentation in
$\w\Gr(2,5)$ format. Then 
\begin{enumerate}
\item $a_\nu<q/3$ for every $\nu$,
\item at most one ambient weight exceeds $q/4$.
\end{enumerate}
\end{lema}

\begin{proof}
The Pfaffian resolution ensures that the affine cone
over $X$ is Cohen--Macaulay. Thus the argument of
\cite[Proposition~2.11 and Remark~2.12]{PS-bounds}
applies in our setting and shows that smoothness
and well-formedness of $X$ imply \(
 X\cap\Sing\PP=\emptyset.
\)
In particular, $X$ is quasismooth.

Let $a>1$ be an ambient weight. Since the corresponding
coordinate point lies outside $X$, at least one Pfaffian
contains a pure power of the corresponding coordinate.
Hence $p_i=ra$ for some integer $r\geq2$, since all
matrix entries have positive degree. Summing $w_j>-w_i$ over $j\ne i$ gives
\[
 \frac q2-w_i>-4w_i,
\]
and hence $w_i>-q/6$. Consequently,
\[
 2a\leq p_i=\frac q2-w_i<\frac{2q}{3},
\]
which gives $a<q/3$. The same bound holds for
$a=1$, since $q\geq5$.

Suppose now that $a>q/4$. Then
$2a\leq p_i<3a$, so $p_i=2a$ and $w_i<0$.
Since $w_i+w_j>0$ for $i\ne j$, at most one
$w_i$ is negative. Thus all ambient weights
exceeding $q/4$ have the same value $a$.

If two such weights occurred, consider the
corresponding coordinate line $\PP(a,a)$.
Only the Pfaffian of degree $2a$ could restrict
nontrivially to this line, since the remaining
Pfaffians have smaller degree and contain no
linear terms. Its restriction is a binary quadratic
and therefore has a zero on $\PP(a,a)$,
contradicting $X\cap\Sing\PP=\emptyset$.
\end{proof}

\begin{lema}\label{lema:pfaffian-degree}
Under the hypotheses of
Lemma~\ref{lema:ambient-weight-bounds}, we have
\[
 D^n\prod_{\nu=0}^{n+3}a_\nu
 =\frac{q^3}{24}-\frac13\sum_{i=1}^5w_i^3.
\]
In particular,
\begin{equation}\label{eq:pfaffian-weight-product}
 \prod_{\nu=0}^{n+3}a_\nu<\frac{q^3}{24}.
\end{equation}
\end{lema}

\begin{proof}
Recall that the Hilbert series of $X$ is
\[
 H_X(t)=\frac{N(t)}
 {\prod_{\nu=0}^{n+3}(1-t^{a_\nu})},
\]
where $N(t)$ is given by
\eqref{eq:wgr25-hilbert}. Since $X$ has dimension
$n$, we have
\[
 D^n=\lim_{t\to1}(1-t)^{n+1}H_X(t).
\]
The denominator has a zero of order $n+4$ at
$t=1$, so $N(t)$ has a zero of order three.
Using
\[
 \lim_{t\to1}\frac{1-t^{a_\nu}}{1-t}=a_\nu,
\]
we obtain
\[
 D^n\prod_\nu a_\nu
 =\lim_{t\to1}\frac{N(t)}{(1-t)^3}
 =-\frac{N'''(1)}6.
\]
Differentiating the Hilbert numerator and using
$N'(1)=N''(1)=0$ gives
\[
 -\frac{N'''(1)}6
 =\frac16\left(
 q^3+\sum_i p_i^3-\sum_i(q-p_i)^3
 \right).
\]
Substituting $p_i=q/2-w_i$ and using
$\sum_iw_i=q/2$, we obtain
\[
 D^n\prod_\nu a_\nu
 =\frac{q^3}{24}-\frac13\sum_iw_i^3.
\]
Since $w_i+w_j>0$ for $i\ne j$, at most one
$w_i$ is negative, in which case each of the
remaining weights exceeds its absolute value.
Thus $\sum_iw_i^3>0$. The inequality follows
since $D^n$ is a positive integer.
\end{proof}
We now combine the preceding lemmas to bound
the adjunction parameter.

\begin{prop}\label{prop:pfaffian-q-bound}
Let $X^n\subset\PP(a_0,\ldots,a_{n+3})$ be a smooth
projective variety of dimension $n\geq1$ with a
well-formed codimension-three presentation in
$\w\Gr(2,5)$ format and canonical weight $\alpha_X$.
Then the adjunction parameter
$q=2\sum_{i=1}^5w_i$ satisfies
\[
 q\leq6n+11+6\max\{\alpha_X,-1\}.
\]
In particular, if $X$ is Fano, then $q\leq6n+5$.
\end{prop}

\begin{proof}
{Put $b=\max\{\alpha_X,-1\}$, so that $\alpha_X\leq b$
and $b\geq-1$.} Suppose that the bound fails. Since $q$ is an
integer, we have
\[
 {q\geq6(n+b+2)\geq12.}
\]
By adjunction,
\begin{equation}\label{eq:pfaffian-weight-sum}
 \sum_{\nu=0}^{n+3}a_\nu
 =q-\alpha_X
 \geq\frac{5q}{6}+n+2.
\end{equation}

Order the ambient weights decreasingly. By
Lemma~\ref{lema:ambient-weight-bounds}, we have
\[
 1\leq a_0\leq\frac q3,\qquad
 1\leq a_\nu\leq\frac q4
 \quad(1\leq\nu\leq n+3).
\]
{Allowing real weights subject to these bounds and the weaker
condition $\sum_\nu a_\nu\geq5q/6+n+2$ from
\eqref{eq:pfaffian-weight-sum}, the product is minimised at}
\[
 \left(\frac q3,\frac q4,\frac q4,2,
 \underbrace{1,\ldots,1}_{n}\right).
\]

Indeed, we may first reduce the sum to
$5q/6+n+2$. For $x\geq y$ and $\delta>0$, we have
\[
 (x+\delta)(y-\delta)
 =xy-\delta(x-y)-\delta^2<xy.
\]
Thus transferring weight from a smaller entry
to a larger one decreases the product, provided
the prescribed bounds are respected. Filling
the first three entries successively to their
upper bounds leaves $n+1$ entries with sum $n+2$.
Their product is minimised when one entry is
two and the remaining entries are one.

Consequently,
\[
 \prod_\nu a_\nu
 \geq\frac q3\left(\frac q4\right)^2\cdot2
 =\frac{q^3}{24},
\]
contradicting
Lemma~\ref{lema:pfaffian-degree}.
{Thus $q\leq6(n+b)+11=6n+11+6\max\{\alpha_X,-1\}$.}

If $X$ is Fano, then $\alpha_X\leq-1$, and
the bound reduces to $q\leq6n+5$.
\end{proof}

\section{The computational search}

Using the format search algorithm \mbox{\cite{BKZ,QJSC}},
we search for numerical candidates for Fano manifolds
of dimensions \mbox{$n=4,5,6$} as quasilinear complete
intersections in weighted projective cones over
\mbox{$\w\Gr(2,5)$}. By Proposition~\ref{prop:pfaffian-q-bound},
the range $1\leq q\leq41$ covers all the embeddings in
Theorem~\ref{thrm:main}. We obtain five numerical candidates
in dimension four, eight in dimension five and nineteen in dimension six.
The largest values of $q$ are $10$, $10$ and $15$, respectively.

\subsection{Six-dimensional candidates}

The six-dimensional search produces the following $19$
candidates. The column $D^6$ denotes the degree with
respect to $D$.

\begingroup
The index column records the adjunction coefficient
$j=\sum_{\nu=0}^{9}a_\nu-q$, which is shown below
to equal the Fano index.
\par\endgroup

\begin{longtable}{c c c c c}
\toprule
$\iota_X$ & $q$ & $\mathbf{w}$ & Ambient space & $D^6$\\
\midrule
\endhead
\evnrow 1&9 &$\half(1,1,1,1,5)$ &$\PP(1^{10})$&25\\
\oddrow 1&9 &$\half(1,1,1,3,3)$ &$\PP(1^{10})$&28\\
\evnrow 1&10&$(0,1,1,1,2)$ &$\PP(1^9,2)$&19\\
\oddrow 1&10&$(1,1,1,1,1)$ &$\PP(1^9,2)$&20\\
\evnrow 1&11&$\half(-1,3,3,3,3)$ &$\PP(1^9,3)$&17\\
\oddrow 1&11&$\half(1,1,3,3,3)$ &$\PP(1^8,2^2)$&13\\
\evnrow 1&12&$(0,1,1,2,2)$ &$\PP(1^8,2,3)$&11\\
\oddrow 1&13&$\half(1,1,1,5,5)$ &$\PP(1^8,3^2)$&9\\
\evnrow 1&13&$\half(1,1,3,3,5)$ &$\PP(1^7,2^2,3)$&7\\
\oddrow 1&14&$(1,1,1,2,2)$ &$\PP(1^7,2,3^2)$&6\\
\evnrow 1&15&$\half(3,3,3,3,3)$ &$\PP(1^7,3^3)$&5\\
\midrule
\oddrow 2&8 &$(0,1,1,1,1)$ &$\PP(1^{10})$&20\\
\evnrow 2&9 &$\half(1,1,1,3,3)$ &$\PP(1^9,2)$&14\\
\oddrow 2&10&$(1,1,1,1,1)$ &$\PP(1^8,2^2)$&10\\
\midrule
\evnrow 3&7 &$\half(1,1,1,1,3)$ &$\PP(1^{10})$&13\\
\oddrow 3&8 &$(0,1,1,1,1)$ &$\PP(1^9,2)$&10\\
\evnrow 3&9 &$\half(1,1,1,3,3)$ &$\PP(1^8,2^2)$&7\\
\oddrow 3&10&$(1,1,1,1,1)$ &$\PP(1^7,2^3)$&5\\
\midrule
\evnrow 5&5 &$\half(1,1,1,1,1)$ &$\PP(1^{10})$&5\\
\bottomrule
\end{longtable}

None of the sixfolds in the table has index $4$.
Every fourfold and fivefold candidate has numerical data corresponding to successive weight-one linear sections of a sixfold candidate.

For the families in Theorem~\ref{thrm:main}, the Hilbert series
give maximum degrees $D^n$ of $13$, $20$ and $28$ in dimensions
four, five and six, respectively. Thus $D^n<2^n$ in each case.
If $-K_X\sim jD\sim rA$ for a Cartier divisor $A$
with $r>j=\sum_\nu a_\nu-q$, write $r/j=u/v$
in lowest terms. Then $v^nD^n=u^nA^n$, so
$u^n$ divides $D^n$, contradicting $u\geq2$.
Hence $\iota_X=j$.

\section{Existence and smoothness of the Fano manifolds}\label{sec:smoothness}

In this section, we establish smoothness of the candidates
in $\w\Gr(2,5)$ format, following \cite{QFWCI,Q-JSC-Fano}.
We give the details of the computations for three index-one
5-folds and one index-one 6-fold.  For each candidate, we realise $X$ as a quasilinear
complete intersection in a weighted projective cone
$Y$ over $\w\Gr(2,5)$. In all the cases considered,
it suffices to adjoin variables of weight one.
The degrees of the defining hypersurfaces are obtained
by removing the ambient weights of $X$ from those of $Y$,
taking their multiplicities into account.
\subsection{Verifying smoothness}
We establish smoothness of the resulting varieties in
two steps. First, we examine the intersection of $X$
with the ambient orbifold strata. By restricting the
defining Pfaffians to the relevant coordinate strata,
we show that a general member avoids these strata.
Second, we establish quasismoothness by examining the
intersection of $X$ with the vertex of the cone $Y$
and the base loci of the linear systems defining the
hypersurface sections. Away from the vertex and these
base loci, quasismoothness follows from successive
applications of Bertini's theorem.

If $s>0$, the vertex of $Y$ is $\PP^{s-1}$,
since all cone variables have weight one. As
$\dim Y=6+s$, the number of defining hypersurfaces
is $\ell=6+s-n\geq s$. Their restrictions to the
vertex are general homogeneous forms of positive
degree and hence have no common zero there.

Let $H\subset Y$ denote the locus where all
weight-one coordinates vanish. This locus contains
the ambient orbifold strata on $Y$ and the base
loci of the defining linear systems. In all the
cases considered, we show that the defining
hypersurfaces have no common point on $H$.
Consequently, $X$ is smooth and the linear system
$|D|$ is base-point-free.

\subsection{Three index-one Fano 5-folds}

We write $X_{p_1,\ldots,p_5}$ for an embedding
defined by the five maximal Pfaffians of degrees
$p_1,\ldots,p_5$. In a list of weights or degrees,
an exponent denotes multiplicity, as in $X_{4^5}$.

\subsubsection*{The case $q=8$}
For $\mathbf w=(0,1,1,1,1)$ we get
$\w\Gr(2,5)\subset\PP(1^4,2^6)$. Take a projective cone $Y$ with
vertex $\PP^4$, so that $\omega_Y\cong\Oh_Y(-13)$. The weight-two locus
is $\Gr(2,4)\subset\PP^5$, a quadric of dimension four. Six general
quadrics restrict to six general linear forms on this locus and
remove it. By Bertini's theorem, we obtain a smooth 5-fold
\[
 X_{4,3,3,3,3}\subset\PP^8,\qquad
 \omega_X\cong\Oh_X(-13+6\cdot2)\cong\Oh_X(-1).
\]
The Hilbert series gives $(-K_X)^5=20$ and $h^0(-K_X)=9$.

\subsubsection*{The case $q=9$}
For $\mathbf w=\frac12(1,1,1,3,3)$ we take a projective cone with
vertex $\PP^4$ over $\w\Gr(2,5)\subset\PP(1^3,2^6,3)$. This gives
$Y\subset\PP(1^8,2^6,3)$ with $\omega_Y\cong\Oh_Y(-14)$.

On $H$, the Pl\"ucker relations reduce to the $2\times2$
minors of $(x_{ij})_{1\leq i\leq3,\,4\leq j\leq5}$.
Five general quadrics restrict to linear forms in these six
weight-two coordinates whose common point in $\PP^5$ misses
the Segre threefold $\PP^2\times\PP^1$. Thus only the
weight-three point remains, and a general cubic removes it
via its $x_{45}$ term. We obtain a smooth 5-fold
\[
 X_{4,4,4,3,3}\subset\PP(1^8,2),\qquad
 \omega_X\cong\Oh_X(-14+5\cdot2+3)\cong\Oh_X(-1),
\]
with $(-K_X)^5=14$ and $h^0(-K_X)=8$.

\subsubsection*{The case $q=10$}
For $\mathbf w=(1,1,1,1,1)$ all ten Pl\"ucker variables have weight
two. We take a cone $Y\subset\PP(1^7,2^{10})$ with vertex $\PP^6$
and $\omega_Y\cong\Oh_Y(-17)$.
On the weight-two locus, which is the ordinary $\Gr(2,5)$ of
dimension six, eight general quadrics restrict to eight general
linear forms. Their intersection there is empty. Eliminating eight
weight-two variables gives a smooth 5-fold
\[
 X_{4^5}\subset\PP(1^7,2^2),\qquad
 \omega_X\cong\Oh_X(-17+8\cdot2)\cong\Oh_X(-1),
\]
with $(-K_X)^5=10$ and $h^0(-K_X)=7$.

\subsection{An index-one Fano 6-fold with \texorpdfstring{$q=12$}{q=12}}
For $\mathbf w=(0,1,1,2,2)$ we get
$\w\Gr(2,5)\subset\PP(1^2,2^3,3^4,4)$. Take a cone with vertex
$\PP^5$. Then $Y\subset\PP(1^8,2^3,3^4,4)$ and
$\omega_Y\cong\Oh_Y(-18)$. To obtain the ambient weights $1^8,2,3$ we
take two quadrics, three cubics and one quartic.

On $H$ we have $x_{12}=x_{13}=0$, so the Pfaffians give
$ac=bc=0$ for $(a,b,c)=(x_{14},x_{15},x_{23})$.
The two quadrics restrict to general linear forms in $a,b,c$
whose common point in $\PP^2$ lies off both the line $c=0$
and the point $a=b=0$. Hence $a=b=c=0$.

The remaining relation is $x_{24}x_{35}-x_{25}x_{34}=0$.
The three cubics restrict to linear forms in these four
weight-three coordinates whose common point in $\PP^3$
misses this quadric. Only the weight-four point remains,
and the quartic removes it via its $x_{45}$ term.
We obtain a smooth 6-fold
\[
 X_{6,5,5,4,4}\subset\PP(1^8,2,3),\qquad
 \omega_X\cong\Oh_X(-18+2\cdot2+3\cdot3+4)\cong\Oh_X(-1),
\]
with $(-K_X)^6=11$ and $h^0(-K_X)=8$.

\section{Fano ladders}

The notion of a ladder of polarised varieties was
introduced in the work of Fujita \cite{Fujita1982}.
Ambro studied ladders on Fano varieties and their
relation to adjunction and coindex \cite{Ambro1999}.
A Fano ladder is a sequence of smooth Fano varieties
obtained by taking successive hyperplane sections
with respect to a fixed polarisation. We use this
construction to organise the Fano manifolds in
$\w\Gr(2,5)$ format.

\begin{thrm}\label{thrm:ladders}
Every family of Fano manifolds of dimension four or
five in Theorem~\ref{thrm:main} is obtained by taking
successive weight-one linear sections of a
six-dimensional family. These families form Fano
ladders of constant coindex.
\end{thrm}

\begin{proof}

By the enumeration, each fourfold or fivefold candidate is
obtained from a candidate one dimension higher by deleting
a weight-one variable, with the $d_{ij}$ unchanged.
After a linear change of coordinates, a general
weight-one linear section $X'$ of a general member
$X$ is obtained by setting a weight-one coordinate
equal to zero. Restriction is surjective on forms
of each degree $d_{ij}$, so $X'$ is a general
member of the corresponding family and hence smooth
by Section~\ref{sec:smoothness}. By adjunction and
the preceding index computation,
\[
 -K_{X'}\sim(\iota_X-1)D|_{X'},\qquad
 \iota_{X'}=\iota_X-1,\qquad c_{X'}=c_X.
\]
Iterating gives the required ladders.
\end{proof}
For the ladders we write $X^n_j$ for a Fano manifold
of dimension $n$ and Fano index $j$. The resulting
families are organised by coindex in
Table~\ref{tab:fano-ladders}.

\begin{table}[htbp]
\centering
\renewcommand{\arraystretch}{1.5}
\setlength{\tabcolsep}{10pt}
\definecolor{ladderblue}{RGB}{225,237,249}
\definecolor{laddergreen}{RGB}{225,242,235}
\definecolor{ladderorange}{RGB}{252,239,215}
\definecolor{ladderpurple}{RGB}{237,229,247}

\begin{tabular}{ccccc}
\toprule
 & \textbf{Coindex $2$}
 & \textbf{Coindex $4$}
 & \textbf{Coindex $5$}
 & \textbf{Coindex $6$}\\
\midrule

\evnrow
$q$ & $5$ & $7,8,9,10$ & $8,9,10$ & $9,\ldots,15$\\
\midrule

\textbf{6-fold}
& \cellcolor{ladderblue}\shortstack{$X^6_5$\\1 family}
& \cellcolor{laddergreen}\shortstack{$X^6_3$\\4 families}
& \cellcolor{ladderorange}\shortstack{$X^6_2$\\3 families}
& \cellcolor{ladderpurple}\shortstack{$X^6_1$\\11 families}\\

\oddrow
& \textcolor{RoyalBlue}{$\Big\downarrow$}
& \textcolor{SeaGreen}{$\Big\downarrow$}
& \textcolor{Orange}{$\Big\downarrow$}
& \\

\textbf{5-fold}
& \cellcolor{ladderblue}\shortstack{$X^5_4$\\1 family}
& \cellcolor{laddergreen}\shortstack{$X^5_2$\\4 families}
& \cellcolor{ladderorange}\shortstack{$X^5_1$\\3 families}
& \\

\oddrow
& \textcolor{RoyalBlue}{$\Big\downarrow$}
& \textcolor{SeaGreen}{$\Big\downarrow$}
&
& \\

\textbf{4-fold}
& \cellcolor{ladderblue}\shortstack{$X^4_3$\\1 family}
& \cellcolor{laddergreen}\shortstack{$X^4_1$\\4 families}
&
& \\
\bottomrule
\end{tabular}

\caption{Fano ladders in $\w\Gr(2,5)$ format.
The vertical arrows represent successive
weight-one linear sections.}
\label{tab:fano-ladders}
\end{table}

The ladder of coindex two is the classical ladder
starting from $\Gr(2,5)$. None of the families in
Theorem~\ref{thrm:main} has coindex three. The eleven
index-one sixfolds of coindex six
are maximal Fano members, since a weight-one section
has trivial canonical class and
Proposition~\ref{prop:dimension-bound-general-cone}
excludes quasismooth seven-dimensional varieties
in this format.

Thus the sixfold families in Theorem~\ref{thrm:main}
determine all the fourfold and fivefold families listed there.
\begin{rmk}[The coindex-three case]
\emergencystretch=1em
The absence of coindex-three families from our list
is consistent with the classification of prime Mukai varieties.
Indeed, for a prime Fano manifold of coindex three
and genus $g$, we have
\[
D^n=2g-2,\qquad h^0(X,\Oh_X(D))=n+g-1.
\]
Since our Pfaffian presentation involves only $n+4$
ambient variables, we have
\[
n+g-1=h^0(X,\Oh_X(D))\leq n+4,
\]
and hence $g\leq5$.

The prime Mukai varieties of genus at most five admit
weighted complete intersection models 
\cite[\S1.1]{BKM}. Their section rings therefore admit
no minimal codimension-three Pfaffian presentation. This
provides a geometric explanation for the absence
of coindex-three families when $\Pic(X)=\ZZ\cdot[D]$.
\end{rmk}

\subsection*{Declaration of generative AI use}

During the preparation of this manuscript, the author
used ChatGPT (GPT-6.2) to improve the language,
readability and organisation of the manuscript and
to assist in refining mathematical arguments.
In particular, the adjunction parameter bound and
its proof were developed with the assistance of
ChatGPT. The author takes full responsibility for
the mathematical content, correctness and conclusions
of the manuscript.

\subsection*{Acknowledgment} I am grateful to Gavin Brown for helpful discussions. This research was supported by the
Interdisciplinary Research Center for Intelligent
Secure Systems (IRC-ISS) at KFUPM under grant
no.~INSS2615.

\bibliographystyle{amsalpha}
\bibliography{References}

@article{PS-bounds,
  title={Bounds for smooth {F}ano weighted complete intersections},
  author={Przyjalkowski, Victor and Shramov, Constantin},
  journal={Communications in Number Theory and Physics},
  year={2020},
  volume = {14},
  number = {3},
  pages = {511--553},
  doi = {10.4310/cntp.2020.v14.n3.a3}
}

@article{Isk1,
  title={{Fano} 3-folds. {I}},
  author={Iskovskikh, V. A.},
  journal={Mathematics of the USSR-Izvestiya},
  volume={11},
  number={3},
  pages={485--527},
  year={1977},
  publisher={IOP Publishing},
  doi = {10.1070/IM1977v011n03ABEH001733}
}

@article{Isk2,
  title={{Fano} 3-folds. {II}},
  author={Iskovskikh, V. A.},
  journal={Mathematics of the USSR-Izvestiya},
  volume={12},
  number={3},
  pages={469--506},
  year={1978},
  publisher={IOP Publishing},
  doi = {10.1070/IM1978v012n03ABEH001994}
}

@article{Ovch-1,
  author  = {Mikhail Ovcharenko},
  title   = {The classification of smooth well-formed {Fano} weighted complete intersections},
  journal = {International Journal of Mathematics},
  year    = {2023},
  volume  = {34},
  number  = {11},
  pages   = {2350064},
  doi     = {10.1142/S0129167X23500647},
  url     = {https://doi.org/10.1142/S0129167X23500647}
}

@article{Ambro1999,
  author  = {Ambro, Florin},
  title   = {Ladders on {Fano} varieties},
  journal = {Journal of Mathematical Sciences},
  volume  = {94},
  number  = {1},
  pages   = {1126--1135},
  year    = {1999},
  doi     = {10.1007/BF02367253}
}

@article{Fujita1982,
  author  = {Fujita, Takao},
  title   = {On polarized varieties of small {$\Delta$}-genera},
  journal = {Tohoku Mathematical Journal},
  volume  = {34},
  number  = {3},
  pages   = {319--341},
  year    = {1982},
  doi     = {10.2748/tmj/1178229197}
}

@article{QFWCI,
  author  = {Qureshi, Muhammad Imran},
  title   = {On the classification of smooth {Fano} weighted
             complete intersections},
  journal = {Acta Universitatis Sapientiae, Mathematica},
  volume  = {17},
  pages   = {20},
  year    = {2025},
  doi     = {10.1007/s44426-025-00020-0},
  url     = {https://doi.org/10.1007/s44426-025-00020-0},
  number = {1}
}

@article{QBAM, 
title={Smooth {Fano} 4-folds in {Gorenstein} formats}, 
volume={104},
 DOI={10.1017/S0004972721000393},
 number={3}, 
 journal={Bulletin of the Australian Mathematical Society},
 publisher={Cambridge University Press}, 
 author={Qureshi, Muhammad Imran}, 
 year={2021}, 
 pages={424--433}
 }

@incollection {Isk-Pro,
    AUTHOR = {Iskovskikh, V. A. and Prokhorov, Yu. G.},
     TITLE = {{F}ano varieties},
 BOOKTITLE = {Algebraic geometry, {V}},
    SERIES = {Encyclopaedia Math. Sci.},
    VOLUME = {47},
     PAGES = {1--247},
 PUBLISHER = {Springer, Berlin},
      YEAR = {1999},
   MRCLASS = {14J45 (14E07 14F22 14K30)},
  MRNUMBER = {1668579},
MRREVIEWER = {Takao Fujita},
}

@article{Q-JSC-Fano,
title = {Terminal {Fano} fourfolds and anticanonical linear sections},
journal = {Journal of Symbolic Computation},
volume = {137},
pages = {102571},
year = {2026},
issn = {0747-7171},
doi = {10.1016/j.jsc.2026.102571},
url = {https://www.sciencedirect.com/science/article/pii/S0747717126000192},
author = {Muhammad Imran Qureshi}

}

@article{QMOC,
  title={Biregular models of log del {P}ezzo surfaces with rigid singularities},
  author={Qureshi, Muhammad Imran},
  journal={Mathematics of Computation},
  volume={88},
  number={319},
  pages={2497--2521},
  year={2019},
  doi = {10.1090/mcom/3432}
}

@article{KMM,
  author  = {Koll{\'a}r, J{\'a}nos and Miyaoka, Yoichi and Mori, Shigefumi},
  title   = {Rational connectedness and boundedness of {F}ano manifolds},
  journal = {Journal of Differential Geometry},
  year    = {1992},
  volume  = {36},
  number  = {3},
  pages   = {765--779},
  doi     = {10.4310/jdg/1214453188}
}

@Article{BKQ,
  Title                    = {{Fano} 3-folds in {$\mathbb{P}^2\times \mathbb{P}^2$} format, {Tom} and {J}erry},
  Author                   = {Brown, G. and Kasprzyk, A. M. and Qureshi, M. I.},
  journal="European Journal of Mathematics",
  year="2018",
  month="Mar",
   day="01",
   volume="4", 
   number="1",
pages="51--72",
  doi = {10.1007/s40879-017-0200-2}
}

@article{BKZ,
author = {Gavin Brown and Alexander M. Kasprzyk and Lei Zhu},
title = {{Gorenstein} formats, canonical and {C}alabi--{Y}au threefolds},
journal = {Experimental Mathematics},
volume = {31},
number = {1},
pages = {146--164},
year  = {2022},
publisher = {Taylor \& Francis},
  doi = {10.1080/10586458.2019.1592036}
}

@InCollection{wg,
  Title                    = {Weighted {G}rassmannians},
  Author                   = {Corti, A. and Reid, M.},
  Booktitle                = {Algebraic geometry: A volume in memory of {Paolo Francia}},
  Publisher                = {de Gruyter},
  Year                     = {2002},

  Address                  = {Berlin},
  Editor                   = {Beltrametti, M. C. and Catanese, F. and Ciliberto, C. and Lanteri, A. and Pedrini, C.},
  Pages                    = {141--164},
  doi = {10.1515/9783110198072.141}
}

@Article{MM,
  Title                    = {Classification of {F}ano {$3$}-folds with {$B_{2}\geq 2$}},
  Author                   = {Mori, S. and Mukai, S.},
  Journal                  = {Manuscripta Math.},
  Year                     = {1981/82},
  Number                   = {2},
  Pages                    = {147--162},
  Volume                   = {36},
  doi = {10.1007/BF01170131}
}

@article {MM2,
    AUTHOR = {Mori, Shigefumi and Mukai, Shigeru},
     TITLE = {Erratum: ``{C}lassification of {F}ano 3-folds with {$B_2 \geq
              2$}'' [{M}anuscripta {M}ath. {\bf 36} (1981/82), no. 2,
              147--162]},
   JOURNAL = {Manuscripta Math.},
  FJOURNAL = {Manuscripta Mathematica},
    VOLUME = {110},
      YEAR = {2003},
    NUMBER = {3},
     PAGES = {407},
  doi = {10.1007/s00229-002-0336-2}
}

@Article{QJSC,
  Title                    = {Computing isolated orbifolds in weighted flag varieties},
  Author                   = {Muhammad Imran Qureshi},
  Journal                  = {Journal of Symbolic Computation},
  Year                     = {2017},
  Pages                    = {457--474},
  Volume                   = {79, Part 2},
  doi = {10.1016/j.jsc.2016.02.018}
}

@Article{QS2,
  Title                    = {Constructing projective varieties in weighted flag varieties {II}},
  Author                   = {Qureshi, M. I.},
  Journal                  = {Math. Proc. Camb. Phil. Soc.},
  Year                     = {2015},

  Month                    = {3},
  Pages                    = {193--209},
  Volume                   = {158},

  Doi                      = {10.1017/S0305004114000620},
  ISSN                     = {1469-8064},
  Issue                    = {02},
  Numpages                 = {17},
  Url                      = {http://journals.cambridge.org/article_S0305004114000620},
  number = {2}
}

@Article{QS,
  Title                    = {Constructing projective varieties in weighted flag varieties},
  Author                   = {Qureshi, M. I. and Szendr{\H o}i, B.},
  Journal                  = {Bulletin of the London Mathematical Society},
  Year                     = {2011},
  Number                   = {4},
  Pages                    = {786--798},
  Volume                   = {43},
  doi = {10.1112/blms/bdr012}
}

@article{BKM,
  author  = {Bayer, Arend and Kuznetsov, Alexander
             and Macr{\`i}, Emanuele},
  title   = {{M}ukai models of {F}ano varieties},
  journal = {J. Reine Angew. Math.},
  volume  = {836},
  year    = {2026},
  pages   = {111--162},
  doi     = {10.1515/crelle-2026-0024}
}

\clearpage
\appendix
\section{Tables of Fano manifolds}\label{equations}
Table~\ref{Fano-Gr25} lists the index-one Fano fourfolds, fivefolds and sixfolds in
$\w\Gr(2,5)$ format. The first column records the degrees of the five
Pfaffian equations (one for each omitted index $i$, of degree $W-w_i$), the weight vector $\mathbf{w}$, and the adjunction parameter $q$. Where several
dimensions are displayed, the numerical invariants are listed in the same order. An exponent in a weight list denotes its multiplicity.
\begingroup
\small
\renewcommand{\arraystretch}{0.95}
\begin{longtable}{@{}lccccc@{}}
\caption{Index-one Fano fourfolds, fivefolds and sixfolds in $\w\Gr(2,5)$ format} \label{Fano-Gr25}\\
\toprule
\multicolumn{1}{c}{Degrees, $\mathbf w$, $q$}&\multicolumn{1}{c}{Dimension}&\multicolumn{1}{c}{ $(-K_X)^n$}&\multicolumn{1}{c}{$h^0(-K_X)$}&\multicolumn{1}{c}{Ambient space}& \multicolumn{1}{l}{Weight Matrix}\\
\cmidrule(lr){1-1}\cmidrule(lr){2-2}\cmidrule(lr){3-4}\cmidrule(lr){5-6}
\endfirsthead
\multicolumn{6}{l}{\vspace{-0.25em}\scriptsize\emph{\tablename\ \thetable{} continued from previous page}}\\
\midrule
\endhead
\multicolumn{6}{r}{\scriptsize\emph{Continued on next page}}\\
\endfoot
\bottomrule
\endlastfoot

\evnrow \shortstack[c]{$X_{3,3,3,3,2}$\\$\mathbf{w}=\frac12(1,1,1,1,3)$\\$q=7$}&
$4$& $13$& $8$& $\PP(1^8)$&
$\begin{matrix}1&1&1&2\\ &1&1&2\\ &&1&2\\ &&&2\end{matrix}$\\

\oddrow \shortstack[c]{$X_{4,3,3,3,3}$\\$\mathbf{w}=(0,1,1,1,1)$\\$q=8$}&
$\begin{matrix}4\\5\end{matrix}$&
$\begin{matrix}10\\20\end{matrix}$&
$\begin{matrix}7\\9\end{matrix}$&
$\begin{matrix}\PP(1^7,2)\\\PP(1^9)\end{matrix}$&
$\begin{matrix} 1&1&1&1\\ &2&2&2\\ &&2&2\\ &&&2\end{matrix}$\\

\evnrow \shortstack[c]{$X_{4, 4, 4, 4, 2
}$\\$\mathbf{w}=\frac 12(1, 1, 1, 1, 5)$\\$q=9$}&
$\begin{matrix}6\end{matrix}$&
$\begin{matrix}25\end{matrix}$&
$\begin{matrix}10\end{matrix}$& $\begin{matrix} \PP(1^{10})\end{matrix}$&

$\begin{matrix} 1&1&1&3\\ &1&1&3\\ &&1&3\\ &&&3
\end{matrix}
$\\

\oddrow \shortstack[c]{$X_{4, 4, 4, 3, 3
}$\\$\mathbf{w}=\frac 12(1, 1, 1, 3, 3)$\\$q=9$}&
$\begin{matrix}4\\5\\6\end{matrix}$&
$\begin{matrix}7\\14\\28\end{matrix}$&
$\begin{matrix}6\\8\\10\end{matrix}$& $\begin{matrix}\PP(1^6,2^2)\\\PP(1^{8},2)\\ \PP(1^{10})\end{matrix}$&

$\begin{matrix} 1&1&2&2\\ &1&2&2\\ &&2&2\\ &&&3
\end{matrix}
$\\

\evnrow \shortstack[c]{$X_{5, 4, 4, 4, 3
}$\\$\mathbf{w}=(0, 1, 1, 1, 2)$\\$q=10$}&
$\begin{matrix}6\end{matrix}$&
$\begin{matrix}19\end{matrix}$&
$\begin{matrix}9\end{matrix}$& $\begin{matrix} \PP(1^9, 2)\end{matrix}$&

$\begin{matrix} 1&1&1&2\\ &2&2&3\\ &&2&3\\ &&&3 \end{matrix}
$\\

\oddrow \shortstack[c]{$X_{4, 4, 4, 4, 4
}$\\$\mathbf{w}=(1, 1, 1, 1, 1)$\\$q=10$}&
$\begin{matrix}4\\5\\6\end{matrix}$&
$\begin{matrix}5\\10\\20\end{matrix}$&
$\begin{matrix}5\\7\\9\end{matrix}$& $\begin{matrix}\PP(1^5,2^3)\\\PP(1^7,2^2)\\\PP(1^9,2)\end{matrix}$&

$\begin{matrix} 2&2&2&2\\ &2&2&2\\ &&2&2\\ &&&2 \end{matrix}
$\\

\evnrow \shortstack[c]{$X_{6, 4, 4, 4, 4
}$\\$\mathbf{w}=\frac 12(-1, 3, 3, 3, 3)$\\$q=11$}&
$\begin{matrix}6\end{matrix}$&
$\begin{matrix}17\end{matrix}$&
$\begin{matrix}9\end{matrix}$& $\begin{matrix} \PP(1^9, 3)\end{matrix}$&

$\begin{matrix} 1&1&1&1\\ &3&3&3\\ &&3&3\\ &&&3
\end{matrix}
$\\

\oddrow \shortstack[c]{$X_{5, 5, 4, 4, 4
}$\\$\mathbf{w}=\frac 12(1, 1, 3, 3, 3)$\\$q=11$}&
$\begin{matrix}6\end{matrix}$&
$\begin{matrix}13\end{matrix}$&
$\begin{matrix}8\end{matrix}$& $\begin{matrix} \PP(1^8, 2^2)\end{matrix}$&

$\begin{matrix} 1&2&2&2\\ &2&2&2\\ &&3&3\\ &&&3
\end{matrix}
$\\

\evnrow \shortstack[c]{$X_{6, 5, 5, 4, 4
}$\\$\mathbf{w}=(0, 1, 1, 2, 2)$\\$q=12$}&
$\begin{matrix}6\end{matrix}$&
$\begin{matrix}11\end{matrix}$&
$\begin{matrix}8\end{matrix}$& $\begin{matrix} \PP(1^8, 2, 3)\end{matrix}$&

$\begin{matrix} 1&1&2&2\\ &2&3&3\\ &&3&3\\ &&&4 \end{matrix}
$\\

\oddrow \shortstack[c]{$X_{6, 6, 6, 4, 4
}$\\$\mathbf{w}=\frac 12(1, 1, 1, 5, 5)$\\$q=13$}&
$\begin{matrix}6\end{matrix}$&
$\begin{matrix}9\end{matrix}$&
$\begin{matrix}8\end{matrix}$& $\begin{matrix} \PP(1^8, 3^2)\end{matrix}$&

$\begin{matrix} 1&1&3&3\\ &1&3&3\\ &&3&3\\ &&&5
\end{matrix}
$\\

\evnrow \shortstack[c]{$X_{6, 6, 5, 5, 4
}$\\$\mathbf{w}=\frac 12(1, 1, 3, 3, 5)$\\$q=13$}&
$\begin{matrix}6\end{matrix}$&
$\begin{matrix}7\end{matrix}$&
$\begin{matrix}7\end{matrix}$& $\begin{matrix} \PP(1^7, 2^2, 3)\end{matrix}$&

$\begin{matrix} 1&2&2&3\\ &2&2&3\\ &&3&4\\ &&&4
\end{matrix}
$\\

\oddrow \shortstack[c]{$X_{6, 6, 6, 5, 5
}$\\$\mathbf{w}=(1, 1, 1, 2, 2)$\\$q=14$}&
$\begin{matrix}6\end{matrix}$&
$\begin{matrix}6\end{matrix}$&
$\begin{matrix}7\end{matrix}$& $\begin{matrix} \PP(1^7, 2, 3^2)\end{matrix}$&

$\begin{matrix} 2&2&3&3\\ &2&3&3\\ &&3&3\\ &&&4 \end{matrix}
$\\

\evnrow \shortstack[c]{$X_{6, 6, 6, 6, 6
}$\\$\mathbf{w}=\frac 12(3, 3, 3, 3, 3)$\\$q=15$}&
$\begin{matrix}6\end{matrix}$&
$\begin{matrix}5\end{matrix}$&
$\begin{matrix}7\end{matrix}$& $\begin{matrix} \PP(1^7, 3^3)\end{matrix}$&

$\begin{matrix} 3&3&3&3\\ &3&3&3\\ &&3&3\\ &&&3
\end{matrix}
$\\
\end{longtable}
\endgroup

\end{document}